\documentclass[11pt]{article}
\usepackage[margin=1in]{geometry}
\usepackage{amsmath,amssymb,amsthm,mathtools,microtype,booktabs,xcolor}
\usepackage{graphicx,tikz}
\usetikzlibrary{arrows.meta}
\usepackage[colorlinks=true,allcolors=blue!50!black]{hyperref}
\newtheorem{theorem}{Theorem}[section]
\newtheorem{proposition}[theorem]{Proposition}
\newtheorem{lemma}[theorem]{Lemma}
\newtheorem{corollary}[theorem]{Corollary}
\theoremstyle{definition}\newtheorem{definition}[theorem]{Definition}
\theoremstyle{remark}
\numberwithin{equation}{section}

\newcommand{\R}{\mathbb R}
\newcommand{\bfS}[1]{\mathbb{S}^{#1}} 
\newcommand{\bfR}[1]{\mathbb{R}^{#1}} 

\allowdisplaybreaks
\title{Generalized rotational embedded \\
minimal hypersurfaces in $S^{2n}$}
\author{Oscar Perdomo}
\date{}
\begin{document}
\maketitle

\begin{abstract}
In this paper, we consider compact immersions of the form
\(
\phi:\bfS{n-1}\times\bfS{n-1}\times\bfS{1}\to\bfS{2n}
\)
with
\(
\phi(y,z,t)=\left(f_2(t)y,f_3(t)z,f_1(t)\right),
\)
where \(y,z\in\bfS{n-1}\) and \(t\in\bfS{1}\).
For every integer \(n>1\), Carlotto and Schulz constructed an
embedded minimal hypersurface in this family. We prove that their
example is the only embedded minimal member, up to ambient isometry,
for every integer \(n\geq2\).
The proof first shows that every embedded profile is strictly convex
in the Euclidean \((X,Y)\) coordinates and has both coordinate
reflection symmetries. It therefore consists of four reflected arcs
with monotone coordinates. A direct analytic shooting comparison
then proves uniqueness of the closing arc.
\end{abstract}


\section{Introduction}

Let \(M\subset \bfS{N+1}\subset \bfR{N+2}\) be an \(N\)-dimensional
closed minimal hypersurface. Minimal hypersurfaces are classical examples
of critical points of a functional, namely the \(N\)-dimensional volume,
and their study plays an important role in mathematics.
Related examples were constructed by Hsiang and Lawson \cite{HL},
who use symmetries to reduce
the problem to finding closed geodesics on a surface equipped with a
suitable Riemannian metric.

One of the simplest minimal surfaces to describe is the Clifford torus,
\[
 \left\{(x_1,x_2,x_3,x_4)\in\bfS{3}:
 x_1^2+x_2^2=\frac12\right\}.
\]
In 1970, Lawson \cite{Lawson1970} conjectured that, up to congruence,
this is the only closed embedded minimal torus in \(\bfS{3}\).
This conjecture, known as the Lawson conjecture, was finally proved
by Brendle \cite{Brendle}.


After constructing a minimal embedding of
\(\bfS{1}\times\bfS{1}\times\bfS{1}\) into \(\bfS{4}\),
Carlotto and Schulz \cite{CS} conjectured that, up to ambient isometry,
their example is the only closed embedded minimal hypersurface of this
topological type in \(\bfS{4}\). As in the Hsiang--Lawson examples,
their construction reduces to finding closed geodesics, described by
an ODE system. Although they stated the conjecture for \(\bfS{4}\),
Carlotto and Schulz \cite{CS} constructed
embedded minimal hypersurfaces of the form
\[
X^n_{CS}:
\bfS{n-1}\times\bfS{n-1}\times\bfS{1}
\longrightarrow
\bfS{2n},
\]
for every integer \(n>1\).

The Carlotto--Schulz hypersurfaces are a particular case of the
``generalized rotational hypersurfaces'' studied by the author
in \cite{P2024}. These hypersurfaces are generated by a closed
hypersurface \(M_0\) contained in the interior of the unit ball
in \(\R^{N-k+1}\), and can be written as
\begin{equation}\label{grh}
M=
\left\{
\left(\sqrt{1-|{\bf m}|^2}\,{\bf y},{\bf m}\right):
{\bf y}\in\bfS{k},\ {\bf m}\in M_0
\right\}
\subset\bfS{N+1}.
\end{equation}
The Carlotto--Schulz examples belong to the subfamily with
\(N=2n-1\), \(k=n-1\), and \(M_0\) a hypersurface of revolution
of topological type \(\bfS{n-1}\times\bfS{1}\). In this case,
the parametrization takes the form
\begin{equation}\label{grh:profile}
\Phi({\bf y},{\bf z},t)
=
\left(f_2(t){\bf y},f_3(t){\bf z},f_1(t)\right),
\qquad
{\bf y},{\bf z}\in\bfS{n-1},\quad t\in\bfS{1},
\end{equation}
where \(f_2,f_3>0\) and
\(f_1^2+f_2^2+f_3^2=1\).

The examples of Carlotto and Schulz were extended to the
constant mean curvature (CMC) setting by Huang and Wei
\cite{HW} and Lai and Wei \cite{LW}. Their constructions
give closed embedded CMC hypersurfaces of the form
\eqref{grh:profile}. In particular, Lai and Wei proved that,
for each \(n\geq2\) and every sufficiently small negative
mean curvature \(H\), there are two non-isometric embedded
examples with the same value of \(H\).
More recently, Firester and Tsiamis \cite{FTCMC} obtained
CMC existence results in a more general setting using
isoparametric foliations. Their construction includes
embedded hypersurfaces of topological type
\(\bfS{p}\times\bfS{q}\times\bfS{1}\)
in \(\bfS{p+q+2}\).

The collection of embedded CMC hypersurfaces of the form
\eqref{grh:profile} appears to be richer still.
In \cite{PCMC2}, the author presented numerical evidence
for an additional one-parameter family in \(\bfS{4}\),
containing embedded examples beyond those constructed in
\cite{HW,LW}. Motivated by the classical Delaunay surfaces,
this family is obtained numerically by desingularizing a
configuration of two totally umbilical three-spheres and
two Clifford hypersurfaces with the same mean curvature.
The numerical family contains both embedded and non-embedded members,
and its minimal member is non-embedded.

These results and numerical observations illustrate the
variety of embedded examples that occurs in the CMC setting.
In this paper, we prove the following result for the minimal case.

\begin{theorem}\label{ode:classification}
For each integer \(n\geq2\), the only closed embedded minimal
hypersurface of the form \eqref{grh:profile}, up to ambient isometry,
is the example constructed by Carlotto and Schulz.
\end{theorem}

The ideas in this paper come from the recent work of the author
and Guoxin Wei \cite{PW}, where we proved the Kleene--M{\o}ller
conjecture on the uniqueness of Angenent's example among compact
embedded rotational self-shrinkers of the same topological type.
The reflection and comparison techniques used here are very
similar to those developed in that work.

The proof has two parts. First, we show that the embedded
profile curve for \(n\geq2\), viewed as a curve in \(\bfS{2}\), must be
invariant under reflection across the equator and the meridian
that exchanges the two spherical factors. Second, we prove
that, for every integer \(n\geq2\), the only minimal example
with these symmetries is the one constructed by Carlotto and Schulz.

Nifa \cite[Theorem~1.2]{N} previously proved uniqueness for
symmetric profiles built from an arc joining this meridian
and the equator perpendicularly, with neither profile
coordinate changing direction. For \(n=2\), his proof uses
computer-assisted numerical integration, with rigorous error bounds
provided by interval arithmetic; see
\cite[Proposition~5.3 and Appendix~A]{N}. For \(n>2\), he used a
deformation argument starting from a simpler Gaussian
weighted model; see \cite[Sections~4--5]{N}.
Here we give a direct analytic proof of uniqueness with both symmetries
for every integer \(n\geq2\). We also derive the reflection
symmetries from embeddedness in every dimension under consideration.

Section \ref{sec:Sym} shows that, for \(n\geq2\), an embedded minimal
hypersurface of the form \eqref{grh:profile} must have the same
reflection symmetries as the Carlotto--Schulz example and 
Section \ref{Uniqueness} then proves uniqueness among profiles with these symmetries.


\section{Embedded examples have double symmetry}\label{sec:Sym}

In this section we show that, for \(n\geq2\), an embedded minimal
hypersurface of the form \eqref{grh:profile} must have the same
reflection symmetries as the Carlotto--Schulz example.
More precisely, its profile curve
\[
 \widetilde{\gamma}(t)
 =\bigl(f_2(t),f_3(t),f_1(t)\bigr)\in\bfS{2}
\]
must be invariant under reflection across the equator \(f_1=0\)
and the meridian \(f_2=f_3\).

To make the arguments closer to those in \cite{PW},
we introduce new coordinates in which the profile curve becomes
\[
 \gamma(\sigma)=\bigl(X(\sigma),Y(\sigma)\bigr)\in
 \Sigma_0=\left\{(X,Y)\in\bfR{2}:|Y|<\frac{\pi}{4}\right\}.
\]

The meridian \(f_2=f_3\) corresponds to the axis \(Y=0\),
and the equator \(f_1=0\) corresponds to the axis \(X=0\).
These coordinates were also considered by Nifa \cite{N}.

Subsection~\ref{subs:cv} explains the change of coordinates.
Subsection~\ref{subs:tvtp} proves that a simple closed profile has exactly
two vertical tangencies. Subsection~\ref{subs:ts1} records the width
and energy comparisons used later.
The main geometric step is Subsection~\ref{subs:thtp}: it excludes
additional horizontal turns and proves strict convexity, using the
comparison of quantities on individual arcs.
Subsection~\ref{subs:ts2} gives a comparison used in both reflections.
Finally, Subsections~\ref{subs:X=0} and~\ref{subs:Y=0} establish
the two reflection symmetries.


\subsection{The change of variables and the ODE}\label{subs:cv}

Following \cite{CS}, we write the profile curve in terms of
\(r=r(s)\) and \(\theta=\theta(s)\) as

\[
 f_2(s)=\sin(r(s))\cos(\theta(s)),\qquad
 f_3(s)=\sin(r(s))\sin(\theta(s)),\qquad
 f_1(s)=\cos(r(s)).
\]
With \(s\) denoting round arc length along the profile curve,
the immersion \eqref{grh:profile} is minimal if and only if
there is a function \(a=a(s)\) satisfying
\[
\begin{aligned}
 r_s&=\cos a,\\
 \theta_s&=\frac{\sin a}{\sin r},\\
 a_s&=\frac{2(n-1)\cot(2\theta)\cos a}{\sin r}
       -(2n-1)\cot r\sin a.
\end{aligned}
\]

Let us set
\begin{equation}\label{ode:change}
 X=-\log\tan(r/2),\qquad Y=\pi/4-\theta,\qquad
 \beta=a+\pi/2,\qquad \frac{d\sigma}{ds}=\frac1{\sin r}.
\end{equation}
Here $0<r<\pi$, $0<\theta<\pi/2$, and consequently
$X\in\mathbb R$, $|Y|<\pi/4$. In particular $r=\pi/2$
corresponds to $X=0$. A direct substitution gives the following system, where primes
denote differentiation with respect to $\sigma$:
\begin{equation}\label{ode:main}
\boxed{\begin{aligned}
 X'&=-\sin\beta,\\
 Y'&=\cos\beta,\\
 \beta'&=(2n-1)\tanh X\cos\beta
       +2(n-1)\tan(2Y)\sin\beta .
\end{aligned}}
\end{equation}

We state \eqref{ode:main} for every $n\geq2$ and put
\[
 m=n-1\geq1,\qquad d=2m+1.
\]

Put
\[
 A(X)=d\tanh X,\qquad B(Y)=2m\tan(2Y),\qquad
 K=A(X)\cos\beta+B(Y)\sin\beta.
\]
Thus $\beta'=K$ is the signed curvature of the new profile curve
$\gamma(\sigma)=(X(\sigma),Y(\sigma))$. Both coordinate axes are
solutions: $(X,Y,\beta)=(\sigma,0,-\pi/2)$ and
$(X,Y,\beta)=(0,\sigma,0)$ satisfy \eqref{ode:main}.
A direct substitution also gives these transformations of solutions:
\begin{equation}\label{ode:reflections}
\begin{aligned}
 &(X,Y,\beta)(\sigma)\longmapsto
       (-X(-\sigma),Y(-\sigma),\pi-\beta(-\sigma)),\\
 &(X,Y,\beta)(\sigma)\longmapsto
       (X(-\sigma),-Y(-\sigma),-\beta(-\sigma)).
\end{aligned}
\end{equation}

We regard $\beta$ as a tangent angle modulo $2\pi$. A closed solution
means that the position and the unit tangent return to their initial
values. The change of variables is one-to-one on the open spherical
region $f_2,f_3>0$. Moreover, from a point of \eqref{grh:profile}
we recover $f_2,f_3$ as the lengths of its first two blocks and $f_1$
as its last coordinate. Since $f_2,f_3>0$, we then recover $\mathbf y$
and $\mathbf z$. Thus, for a regular profile, the immersion is an
embedding precisely when the profile is simple.

\subsection{Two vertical turning points}\label{subs:tvtp}
The coefficients satisfy $A(0)=B(0)=0$, $A',B'>0$ and
\[
 B'(Y)-A'(X)=4m\sec^2(2Y)-(2m+1)\operatorname{sech}^2X
 \geq2m-1>0.
\]
Here derivatives of $A$ and $B$ are taken in their own variables.
Put $u=X'=-\sin\beta$ and $v=Y'=\cos\beta$. The system becomes
\begin{equation}\label{global:ode}
 X'=u,\qquad Y'=v,\qquad u'=-Kv,\qquad v'=Ku,
 \qquad K=A(X)v-B(Y)u.
\end{equation}
Use the positive integrating factor
\[
 W(X,Y)=\operatorname{sech}^dX\cos^m(2Y)>0.
\]
Its logarithmic derivatives are $-A$ and $-B$, so
$W'=-(Au+Bv)W$. A direct computation gives
\begin{equation}\label{global:kflux}
 (WK)'=-W(B'-A')uv.
\end{equation}
Thus $WK$ is strictly monotone on an arc where $u,v$ have fixed
nonzero signs.

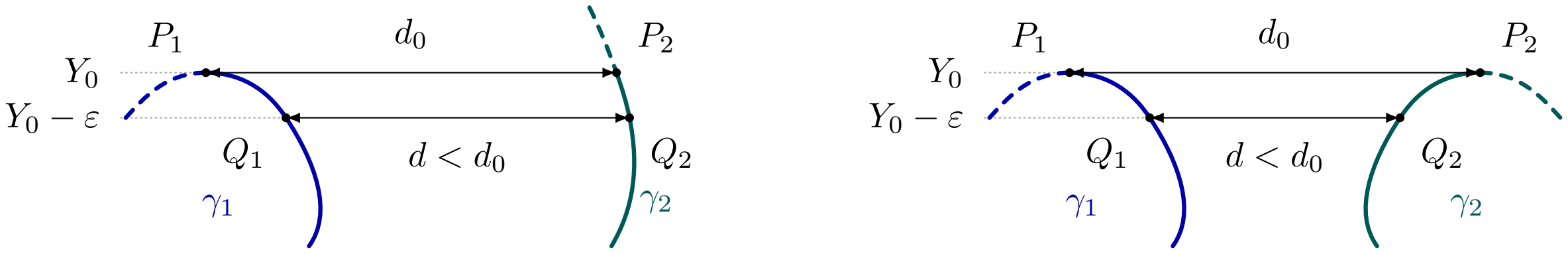
\begin{figure}[htbp]
\centering
\begin{minipage}[b]{.48\textwidth}
\centering
\begin{tikzpicture}[
  x=1cm,y=1cm,font=\small,line cap=round,line join=round,
  leftarc/.style={very thick,blue!65!black},
  rightarc/.style={very thick,teal!70!black},
  separationsegment/.style={thin,{Latex[length=1.4mm]}-{Latex[length=1.4mm]}}
]
\coordinate (P1) at (.65,2.35);
\coordinate (P2) at (4.75,2.35);
\coordinate (Q1) at (1.45,1.90);
\coordinate (Q2) at (4.88,1.90);

\draw[gray!65,densely dotted] (-.20,2.35)--(P1);
\draw[gray!65,densely dotted] (-.20,1.90)--(Q1);
\node[anchor=east] at (-.27,2.35) {$Y_0$};
\node[anchor=east] at (-.27,1.90) {$Y_0-\varepsilon$};

\draw[leftarc,dashed] (-.15,1.90)
  .. controls (.03,2.10) and (.25,2.35) .. (P1);
\draw[leftarc] (P1)
  .. controls (1.05,2.35) and (1.30,2.13) .. (Q1)
  .. controls (1.75,1.45) and (1.92,.95) .. (1.68,.62);
\draw[rightarc,dashed] (4.48,3.00)
  .. controls (4.58,2.80) and (4.68,2.55) .. (P2);
\draw[rightarc] (P2)
  .. controls (4.81,2.18) and (4.85,2.05) .. (Q2)
  .. controls (4.98,1.40) and (4.92,.99) .. (4.70,.62);

\draw[separationsegment] (P1)--node[above=3pt] {$d_0$} (P2);
\draw[separationsegment] (Q1)--node[below=3pt] {$d<d_0$} (Q2);
\foreach \p in {P1,P2,Q1,Q2} \fill (\p) circle (1.25pt);
\node[above left=2pt] at (P1) {$P_1$};
\node[above right=2pt] at (P2) {$P_2$};
\node[below left=2pt] at (Q1) {$Q_1$};
\node[below right=2pt] at (Q2) {$Q_2$};
\node[blue!65!black] at (.78,1.02) {$\gamma_1$};
\node[teal!70!black] at (5.15,1.06) {$\gamma_2$};
\end{tikzpicture}\par\smallskip
\small (a) One horizontal tangent.
\end{minipage}\hfill
\begin{minipage}[b]{.48\textwidth}
\centering
\begin{tikzpicture}[
  x=1cm,y=1cm,font=\small,line cap=round,line join=round,
  leftarc/.style={very thick,blue!65!black},
  rightarc/.style={very thick,teal!70!black},
  separationsegment/.style={thin,{Latex[length=1.4mm]}-{Latex[length=1.4mm]}}
]
\coordinate (P1) at (.65,2.35);
\coordinate (P2) at (4.75,2.35);
\coordinate (Q1) at (1.45,1.90);
\coordinate (Q2) at (3.95,1.90);

\draw[gray!65,densely dotted] (-.20,2.35)--(P1);
\draw[gray!65,densely dotted] (-.20,1.90)--(Q1);
\node[anchor=east] at (-.27,2.35) {$Y_0$};
\node[anchor=east] at (-.27,1.90) {$Y_0-\varepsilon$};

\draw[leftarc,dashed] (-.15,1.90)
  .. controls (.03,2.10) and (.25,2.35) .. (P1);
\draw[leftarc] (P1)
  .. controls (1.05,2.35) and (1.30,2.13) .. (Q1)
  .. controls (1.75,1.45) and (1.92,.95) .. (1.68,.62);
\draw[rightarc,dashed] (P2)
  .. controls (5.15,2.35) and (5.37,2.10) .. (5.55,1.90);
\draw[rightarc] (P2)
  .. controls (4.35,2.35) and (4.10,2.13) .. (Q2)
  .. controls (3.65,1.45) and (3.48,.95) .. (3.72,.62);

\draw[separationsegment] (P1)--node[above=3pt] {$d_0$} (P2);
\draw[separationsegment] (Q1)--node[below=3pt] {$d<d_0$} (Q2);
\foreach \p in {P1,P2,Q1,Q2} \fill (\p) circle (1.25pt);
\node[above left=2pt] at (P1) {$P_1$};
\node[above right=2pt] at (P2) {$P_2$};
\node[below left=2pt] at (Q1) {$Q_1$};
\node[below right=2pt] at (Q2) {$Q_2$};
\node[blue!65!black] at (.78,1.02) {$\gamma_1$};
\node[teal!70!black] at (4.62,1.02) {$\gamma_2$};
\end{tikzpicture}\par\smallskip
\small (b) Two horizontal tangents.
\end{minipage}
\caption{At a nearby common height, the separation decreases.
These are schematic local configurations. Maxima are shown;
for minima, use a nearby higher level.}
\label{fig:separation-cases}
\end{figure}

\begin{lemma}\label{geom:separation}
For two arcs of smooth simple closed solutions of \eqref{ode:main},
the horizontal separation $X_2-X_1>0$ between points
$(X_1,Y)$ and $(X_2,Y)$ has no local minimum at a pair of
interior points. The same conclusion holds if one or both points
are horizontal endpoints whose inward tangents point toward the
other point.
\end{lemma}
\begin{proof}
Suppose that $d_0=X_2-X_1>0$ is such a minimum, attained at
$P_i=(X_i,Y_0)$. We consider three cases.

\emph{Neither tangent is horizontal.}
Write the arcs locally as $X=\xi_i(Y)$. They satisfy
\begin{equation}\label{global:inverse}
 \frac{\xi_{YY}}{1+\xi_Y^2}=B(Y)\xi_Y-A(\xi).
\end{equation}
At the minimum their slopes agree, say to $p$. Hence
\[
 (\xi_2-\xi_1)_{YY}
 =-(1+p^2)\{A(\xi_2)-A(\xi_1)\}<0,
\]
which is impossible at a local minimum.

\emph{Exactly one tangent is horizontal.}
Move the point with horizontal tangent a horizontal distance $s>0$
toward the other point. Its height changes by $O(s^2)$.
Choose the point on the other arc at this same new height.
Since that arc has a nonhorizontal tangent, its horizontal movement
is only $O(s^2)$. The separation therefore becomes
$d(s)=d_0-s+O(s^2)<d_0$ for small $s>0$;
see Figure~\ref{fig:separation-cases}(a).

\emph{Both tangents are horizontal.}
At either point, $Y_{\sigma\sigma}=-B(Y_0)$.
The common height is nonzero, since a horizontal tangent on $Y=0$
would force the straight axis by uniqueness.
Thus both points are strict maxima if $Y_0>0$, or strict minima
if $Y_0<0$.
At a nearby lower height in the first case, or higher height in the
second, take the right branch at $P_1$ and the left branch at $P_2$.
Both points move into the gap, so their separation decreases;
see Figure~\ref{fig:separation-cases}(b).
\end{proof}

\begin{proposition}\label{global:vertical}
For every integer $m\geq1$, a smooth simple closed solution of
\eqref{ode:main} has exactly two vertical tangencies: one at $X>0$
and one at $X<0$. Consequently, it is the union of two graphs
$Y=f(X)>g(X)$ on $(X_-,X_+)$, where $X_-<0<X_+$ are its
minimum and maximum abscissas.
\end{proposition}

\begin{proof}
At a vertical tangent, $X''=-A(X)$. The point cannot have $X=0$,
since uniqueness would force the straight axis. Thus vertical
tangencies are nondegenerate and finite in number. Those at $X>0$
are strict maxima of $X$, and those at $X<0$ are strict minima.
They alternate along the closed curve.

Between consecutive vertical tangencies there is a horizontal one.
Otherwise, orient the intervening arc from a positive-$X$ maximum
to a negative-$X$ minimum. Then $u<0$, while $v$ has a fixed
nonzero sign. If $v>0$, \eqref{global:kflux} makes $WK$ strictly
increasing, although its initial value is positive and its final
value negative. If $v<0$, it makes $WK$ strictly decreasing from
a negative value to a positive one. Both are impossible.
Here we used $K=A(X)v$ and $v=\pm1$ at the vertical endpoints.

Similarly, at a horizontal tangent, $Y''=-B(Y)$.
Uniqueness excludes $Y=0$, so horizontal tangencies are also
nondegenerate and finite in number, with maxima at $Y>0$ and
minima at $Y<0$.

We now adapt the compact-arc comparison of
Kleene--M\o ller~\cite[Proposition~2(2), arXiv pp.~19--20]{KM}.
Suppose there were two positive-$X$ vertical tangencies.
Around each, take the arc from its last preceding horizontal
tangent to its first following horizontal tangent.
Each chosen arc has exactly one vertical tangent and no interior
horizontal tangent. It is therefore a graph $X=\xi(Y)$.
Its inward tangents at both endpoints are $+e_X$, and its endpoint
heights straddle zero. The two arcs consequently cross $Y=0$
at distinct points.

Call the arc with the leftmost crossing $\gamma_1$, and let
$\gamma_2$ be its complementary arc, including both endpoints.
Consider pairs at the same height with the point of $\gamma_1$
to the left of the point of $\gamma_2$. Such pairs exist at
height zero.

Let $\tau_0$ be the infimum of these positive horizontal
separations. Choose pairs $(P_i,Q_i)$ whose separations
converge to $\tau_0$.

Since both arcs are compact, after passing to a subsequence,
$P_i\to P\in\gamma_1$ and $Q_i\to Q\in\gamma_2$.
The limiting points have the same height and horizontal
separation $\tau_0$.

If $\tau_0=0$, simplicity implies that $P=Q$ is a shared endpoint.
Near that endpoint, however, $\gamma_1$ departs to the right
and $\gamma_2$ to the left, contradicting $X(P_i)<X(Q_i)$.
Thus $\tau_0>0$, and the limiting pair attains this minimum.
If either point is an endpoint, its inward tangent points toward
the other point: it is $+e_X$ on $\gamma_1$ and $-e_X$ on $\gamma_2$.
Thus Lemma~\ref{geom:separation} applies in every case,
giving a contradiction.

There is therefore at most one positive-$X$ vertical tangency.
The maxima and minima of the periodic function $X$ alternate
and have equal counts. Since there is at least one of each,
there is exactly one vertical tangency on each side.
Between them $X$ is strictly monotone, giving the two graphs.
\end{proof}

\subsection{The width and the energy of a graph}\label{subs:ts1}
Each graph supplied by Proposition~\ref{global:vertical} satisfies
\begin{equation}\label{global:direct}
 \frac{y''}{1+y'^2}=A(X)y'-B(y).
\end{equation}

\begin{lemma}\label{global:widthmaximum}
Let $Y=f(X)>g(X)$ be the two graphs of a smooth simple closed
solution of \eqref{ode:main}, for an integer $m\geq1$.
Their width $\delta=f-g$ has exactly one critical point, a strict
maximum. It increases before that point and decreases after it.
The same conclusion holds for two inverse graph solutions
$X=f(Y)>g(Y)$ of \eqref{global:inverse} that meet at both
endpoints of their common interval.
\end{lemma}
\begin{proof}
The width is positive in the open interval and zero at both endpoints,
so it has an interior maximum. At any critical point its two graph
slopes agree, say $f'=g'=p$. Subtracting \eqref{global:direct} gives
\[
 \delta''=-(1+p^2)\{B(f)-B(g)\}<0.
\]
Thus every critical point is a strict maximum. Between two strict maxima there would be an interior minimum,
contradicting this inequality. This proves uniqueness
and the stated derivative signs. For inverse graphs, the same
subtraction uses the strictly increasing restoring function $A$
in place of $B$.
\end{proof}

Put $G(y)=-m\log\cos(2y)$, so $G'=B$ and $G$ is even.
For a graph solution define
\begin{equation}\label{global:energy}
 E_y=\tfrac12\log(1+y'^2)+G(y).
\end{equation}
Differentiating and using \eqref{global:direct} gives
\begin{equation}\label{global:energyderivative}
 E_y'=y'\left(\frac{y''}{1+y'^2}+B(y)\right)=A(X)y'^2.
\end{equation}
In particular, when a graph returns to its initial height after
starting at $X=0$ and moving to the right, its absolute slope has
strictly increased, provided the graph is nonconstant.

\subsection{Convexity and the two horizontal tangencies}\label{subs:thtp}
Let $c$ be the unique maximum point of the width $\delta=f-g$ from
Lemma~\ref{global:widthmaximum}. Thus
\[
 \delta'>0\quad(X<c),\qquad \delta'<0\quad(X>c).
\]
Every horizontal point is nondegenerate: the system gives
$Y_{\sigma\sigma}=-B(Y)$ there, and a horizontal point on $Y=0$
would force the straight axis. Consequently all maxima are positive,
all minima are negative, and there are finitely many horizontal points.

The endpoint slopes of $f$ are $+\infty,-\infty$, while those of $g$
are $-\infty,+\infty$.

\begin{definition}\label{def:additionalturn}
Let $Y=f(X)>g(X)$ be the two graphs of a smooth simple closed
solution of \eqref{ode:main}, between its extreme abscissas
$X_-$ and $X_+$. An \emph{additional turn} is a minimum of $f$
or a maximum of $g$ in $(X_-,X_+)$.
\end{definition}

If there are no additional turns, $f$ has one maximum and $g$ one
minimum, giving exactly two horizontal tangencies. We will exclude
additional turns by comparing positive quantities on different arcs.

The weight $W$ is even in each coordinate and strictly decreases when
either $|X|$ or $|Y|$ increases with the other coordinate fixed.
For a direct graph and an inverse graph, define respectively
\[
 \mathcal I_f(X)=\frac{W(X,f(X))^2}{1+f_X(X)^2},\qquad
 \mathcal J_\xi(Y)=\frac{W(\xi(Y),Y)^2}{1+\xi_Y(Y)^2}.
\]
The graph equations give the useful identities
\begin{equation}\label{geom:squared}
 (\mathcal I_f)_X=-2A(X)W(X,f)^2,\qquad
 (\mathcal J_\xi)_Y=-2B(Y)W(\xi,Y)^2.
\end{equation}
Their right sides contain no graph slope, which makes comparisons
between different arcs particularly simple.
Indeed, $u^2+v^2=1$ and \eqref{global:ode} give
\[
 (Wu)'=-WA,\qquad (Wv)'=-WB.
\]
Since $\mathcal I_f=(Wu)^2$ and $\mathcal J_\xi=(Wv)^2$,
differentiating the squares and dividing by $u$ and $v$,
respectively, gives \eqref{geom:squared}.

We will also use the quantity
\begin{equation}\label{geom:momentum}
 \mathcal P=\operatorname{sech}^dX\,|v|,\qquad
 \mathcal P_\sigma
 =-\operatorname{sign}(v)\operatorname{sech}^dX\,B(Y)u^2
 \quad(v\ne0).
\end{equation}
Indeed, $v_\sigma=Ku$ and $K-Av=-Bu$ give this formula directly.
The value of $\mathcal P$ is independent of the orientation chosen
for the arc. When we choose a direction of traversal below, $u,v$
refer to the unit tangent in that direction. On a graph it is
\[
 \mathcal P_f(X)
 =\operatorname{sech}^dX\,
   \frac{|f_X|}{\sqrt{1+f_X^2}}.
\]
When two graph arcs are compared at points with the same $|X|$,
the larger absolute slope gives the larger value of $\mathcal P$.

\begin{lemma}\label{geom:inversearms}
Let $L,R\in C^2((y_-,y_+))$ be solutions of
\eqref{global:inverse}, with $L<R$ throughout $(y_-,y_+)$.
If $R_Y>L_Y$ on $(y_+-\varepsilon,y_+)$ for some
$0<\varepsilon<y_+-y_-$, then $R_Y>L_Y$ throughout $(y_-,y_+)$.
\end{lemma}

\begin{proof}
At any zero of $R_Y-L_Y$, equation \eqref{global:inverse} gives
\[
 (R-L)_{YY}=-(1+L_Y^2)\{A(R)-A(L)\}<0.
\]
Thus the derivative of $R-L$ can only change from positive to
negative. Since it is positive near the upper endpoint, it is
positive everywhere.
\end{proof}

\begin{lemma}\label{geom:zerocrossings}
Let $Y=g(X)$ solve \eqref{global:direct}, and let $0<r_1<r_2$
be consecutive zeroes of $g$. Then
$\mathcal P_g(r_2)<\mathcal P_g(r_1)$,
where $\mathcal P_g$ denotes the quantity $\mathcal P$ in
\eqref{geom:momentum} evaluated along this graph.
\end{lemma}
\begin{proof}
Replacing $g$ by $-g$ if necessary, we may assume that $g>0$
between $r_1$ and $r_2$; this preserves the graph equation and
$\mathcal P_g$. The segment has exactly one critical point,
since every critical point is a strict maximum. Let $Y_{\max}$
be its maximum height, and write its two arms as inverse graphs
$0<L<R$ on $(0,Y_{\max})$.
Both arms approach the same horizontal tangent, where $v=0$.
Since $\mathcal J=(Wv)^2$, both values tend to zero there.
As $W(R,Y)<W(L,Y)$, \eqref{geom:squared} gives
\[
 (\mathcal J_R-\mathcal J_L)_Y
 =-2B(Y)\{W(R,Y)^2-W(L,Y)^2\}>0.
\]
Thus $\mathcal J_R-\mathcal J_L$ is strictly increasing on
$(0,Y_{\max})$ and tends to zero as $Y\uparrow Y_{\max}$.
Consequently, $\mathcal J_R(0)<\mathcal J_L(0)$.
Since $L(0)=r_1$, $R(0)=r_2$, and $\mathcal J=\mathcal P^2$
at $Y=0$, this proves the assertion.
\end{proof}

\subsubsection{Where an additional turn could occur}
The next lemma concerns the last additional turn in increasing $X$.
Its conclusion will locate all such turns.

\begin{lemma}\label{geom:lastturn}
Let $Y=f(X)>g(X)$ be the two graphs of a smooth simple closed
solution of \eqref{ode:main}, and let $c$ be the unique maximum
point of $f-g$. Suppose additional turns exist, and let $t$ be
their largest abscissa. Assume $t\geq c$. If $g$ has a maximum
at $t$, its following minimum has strictly negative abscissa.
If $f$ has a minimum at $t$, its following maximum has strictly
negative abscissa.
\end{lemma}

\begin{proof}
Assume first that the last additional turn is a maximum of $g$
at $X=t$. Put $y_+=g(t)>0$, and let $(x_{\min},y_-)$ be the
following minimum of $g$, with $x_{\min}>t$ and $y_-<0$.
By the choice of $t$, there is no later maximum of $g$
and no later minimum of $f$. Thus $g$ increases strictly from
$x_{\min}$ to the right endpoint. Also, $f_X(t)=\delta'(t)\leq0$.
If equality holds, $t$ is a strict maximum of $f$, since $f(t)>0$.
Hence $f_X<0$ just after $t$. A first later zero of $f_X$ would
be a minimum of $f$, contradicting the choice of $t$.
Therefore $f$ decreases strictly throughout $(t,X_+)$.

Travel from the minimum in both directions until reaching height $y_+$.
This gives inverse arms $L<R$ on $(y_-,y_+)$.
The left arm follows $g$ back to $t$, with $L_Y<0$ and
$L_Y\to-\infty$ as $Y\uparrow y_+$.
The right arm follows $g$ toward the rightmost point and, if necessary,
continues on $f$. It reaches height $y_+$ at a regular point because
$f(t)>y_+$ and $f$ decreases strictly after $t$.
Thus $R_Y$ has a finite limit at $y_+$, so $R_Y>L_Y$ near $y_+$.
Lemma~\ref{geom:inversearms} gives $R_Y>L_Y$ throughout $(y_-,y_+)$.

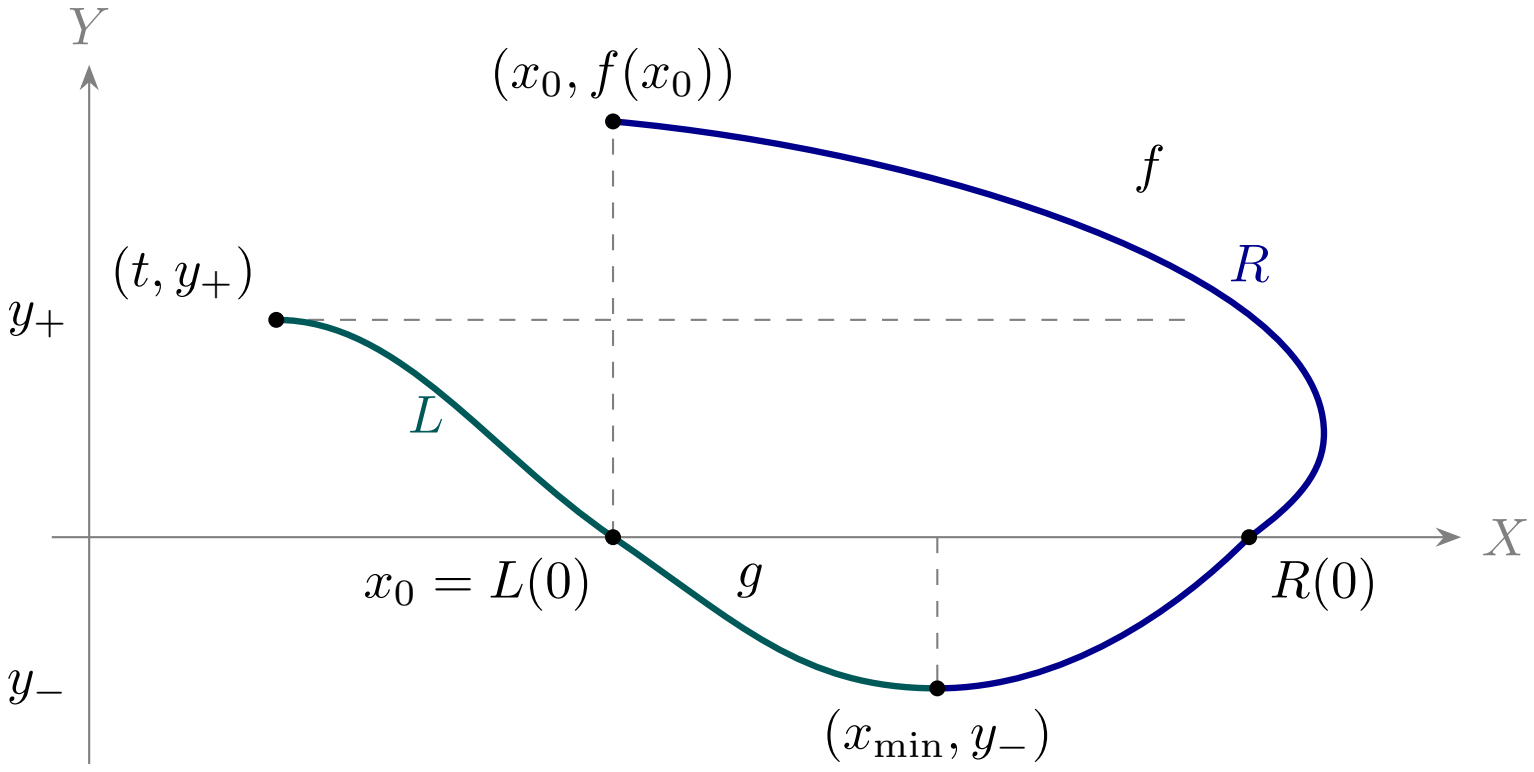
\begin{figure}[htbp]
\centering
\begin{tikzpicture}[x=1.65cm,y=1.25cm,>=Stealth,
  every node/.style={font=\small}]
\draw[->,gray] (-.15,0)--(5.5,0) node[right]{$X$};
\draw[->,gray] (0,-1.2)--(0,2.5) node[above]{$Y$};
\draw[dashed,gray] (.75,1.15)--(4.45,1.15);
\draw[very thick,teal!70!black]
 (.75,1.15) .. controls (1.25,1.15) and (1.6,.45) .. (2.1,0)
 .. controls (2.6,-.45) and (2.85,-.8) .. (3.4,-.8);
\draw[very thick,blue!55!black]
 (3.4,-.8) .. controls (3.9,-.8) and (4.35,-.4) .. (4.65,0)
 .. controls (4.85,.19) and (4.95,.35) .. (4.95,.55)
 .. controls (4.95,1.4) and (3.35,2.05) .. (2.1,2.2);
\draw[dashed,gray] (2.1,0)--(2.1,2.2);
\draw[dashed,gray] (3.4,0)--(3.4,-.8);
\fill (.75,1.15) circle(1.5pt) node[above left]{$(t,y_+)$};
\fill (2.1,0) circle(1.5pt) node[below left]{$x_0=L(0)$};
\fill (3.4,-.8) circle(1.5pt) node[below]{$(x_{\min},y_-)$};
\fill (4.65,0) circle(1.5pt) node[below right]{$R(0)$};
\fill (2.1,2.2) circle(1.5pt) node[above]{$(x_0,f(x_0))$};
\node[teal!70!black] at (1.35,.65) {$L$};
\node[blue!55!black] at (4.65,1.45) {$R$};
\node at (4.25,1.95) {$f$};
\node at (2.65,-.23) {$g$};
\node[left] at (0,1.15) {$y_+$};
\node[left] at (0,-.8) {$y_-$};
\end{tikzpicture}
\caption{The hypothetical last lower maximum and its following minimum.
The right inverse arm may pass around the rightmost point.
This is a schematic configuration, not a computed solution.}
\label{fig:trough}
\end{figure}

Suppose, toward a contradiction, that $x_{\min}\geq0$.
First consider $x_{\min}>0$. The sum $L+R$ starts positive.
While it remains positive below height zero, $|R|>|L|$, hence
$W(R,Y)<W(L,Y)$ and $(\mathcal J_R-\mathcal J_L)_Y<0$.
Both $\mathcal J$ values tend to zero as $Y\downarrow y_-$.
If $L+R$ first became zero at a height $Y_0\leq0$, we would have
$\mathcal J_R(Y_0)<\mathcal J_L(Y_0)$.
At this height $R=-L$, so evenness of $W$ gives equal weights.
The definition of $\mathcal J$ then yields
$|R_Y(Y_0)|>|L_Y(Y_0)|$.
Since $L_Y<0$ and $R_Y>L_Y$, this forces $R_Y>-L_Y$, or
$(L+R)_Y(Y_0)>0$, contrary to a first zero from above.
Thus $L+R$ stays positive up to $Y=0$, and
$\mathcal J_R(0)<\mathcal J_L(0)$.
If $x_{\min}=0$, reflection and regular ODE uniqueness at the
horizontal tangent on $X=0$ give $R=-L$, so
$\mathcal J_R(0)=\mathcal J_L(0)$.

For the second comparison, set $x_0=L(0)>t\geq c$.
Since $g(x_0)=0$ and $\delta'(x_0)<0$, we have
$f_X(x_0)<g_X(x_0)<0$, hence
$\mathcal P_f(x_0)>\mathcal P_g(x_0)$.
Start at $(x_0,f(x_0))$ on the upper graph, directly above $(x_0,0)$.
Travel right on $f$, round the rightmost point if needed,
and stop at $(R(0),0)$.
Along this path $v<0$ and $Y\geq0$, so
\eqref{geom:momentum} says that $\mathcal P$ does not decrease.
Its value at $(R(0),0)$ is therefore at least $\mathcal P_f(x_0)$,
which is strictly greater than $\mathcal P_g(x_0)$.
At height zero $\mathcal J=\mathcal P^2$, so
$\mathcal J_R(0)>\mathcal J_L(0)$, a contradiction in both cases
$x_{\min}>0$ and $x_{\min}=0$. Hence $x_{\min}<0$.

Finally, reflecting the entire solution in $Y=0$ interchanges a minimum
of $f$ with a maximum of the new lower graph. This proves the other case.
\end{proof}

\begin{lemma}\label{geom:location}
Let $Y=f(X)>g(X)$ be the two graphs of a smooth simple closed
solution of \eqref{ode:main}, and let $c$ be the unique maximum
point of $f-g$. If additional turns exist, we may reflect the
entire solution so that $c>0$, all additional turns lie in $(0,c)$,
and all horizontal tangencies have positive abscissa. The first
additional turn can be taken to be a maximum of $g$, at $X=t$.
Before $t$, $f$ increases strictly; on $X\leq0$, $g$ decreases strictly.
\end{lemma}
\begin{proof}
First replace $X$ by $-X$ if needed so that $c\geq0$.
If the last additional turn were at or to the right of $c$,
Lemma~\ref{geom:lastturn} would put its following extremum at a
negative abscissa, although that extremum lies farther to the right.
Thus every additional turn is left of $c$.

Now reverse $X$ and apply the same lemma to what was the first
additional turn. In the reversed coordinates it is the last one,
and it lies to the right of the new width maximum $-c$.
Its following extremum has negative abscissa.
In the original coordinates, the extremum preceding the first
additional turn therefore has positive abscissa.
Every additional turn consequently lies in $(0,c)$; in particular $c>0$.

Reflect in $Y=0$ if necessary to make the first additional turn a
maximum of $g$, at $t$. Then $f_X(t)=\delta'(t)>0$.
An earlier maximum of $f$ would require an earlier minimum of $f$
before its slope became positive again. That would be an earlier
additional turn. Thus $f$ increases up to $t$.
On $g$ there is just one preceding minimum; two minima would require
an earlier maximum. Its abscissa is positive by the preceding paragraph.
There are no other horizontal points before $t$, and every later one
also has positive abscissa. This proves all the assertions.
\end{proof}

\subsubsection{The two halves must meet after reflection}
We need one elementary geometric fact before excluding the first
additional turn. The reflection in this lemma is applied to a curve;
its invariance under that reflection is not assumed.

\begin{lemma}\label{geom:mirrorintersection}
Unless a smooth simple closed solution of \eqref{ode:main} is
invariant under $X\mapsto-X$, its part in $X>0$ and the reflection
of its part in $X<0$ intersect away from the axis.
\end{lemma}
\begin{proof}

If either graph has zero slope at $X=0$, reflection followed by
parameter reversal fixes the regular initial data, giving invariance.
Suppose then that the two open halves are disjoint and that both
slopes are nonzero.

Each half-curve, together with the segment joining its endpoints
on $X=0$, bounds a closed region. Intersect both regions with
vertical lines, up to the smaller of their maximal $X$ coordinates.
The resulting intervals coincide at $X=0$ and overlap for small
$X>0$. The order of their four endpoints cannot change while both
intervals are nondegenerate, since endpoints from different
intervals could coincide only if the half-curves intersected.

The intervals therefore continue to overlap until one collapses
to a point. They cannot collapse simultaneously, since their
limiting points would then coincide. At the first collapse, the
point lies strictly inside the other interval, because the
half-curves are disjoint. Since the endpoint order has not changed,
the intervals must have been nested throughout their common range.
After reflecting in $X=0$ if necessary, the outer half is formed by
$Y=f(X)$ and $Y=g(X)$, and the inner half by $Y=f(-X)$ and $Y=g(-X)$.
Their ordering near the axis gives $p=f_X(0)>0$ and $q=g_X(0)<0$.

Take the least positive horizontal separation $\tau_0$ with the inner
point to the left of the outer point. Such a pair exists, for example
at height $f(0)$, since the outer arc starts by rising and ends at
$g(0)<f(0)$. The minimum is attained by compactness. Indeed, a
separation tending to zero would force both points toward the same
joint on the axis. Near each joint the two arcs depart on opposite
sides of its height. Geometrically, $\tau_0$ is the first positive
translation of the inner arc to the right that meets the outer arc.

\begin{figure}[htbp]
\centering
\begin{tikzpicture}[x=2.1cm,y=1.3cm,>=Stealth,
  every node/.style={font=\small}]
\draw[->,gray] (0,-1.75)--(0,1.95) node[above]{$Y$};
\draw[->,gray] (-.1,0)--(4.3,0) node[right]{$X$};
\draw[very thick,blue!55!black]
 (0,1) .. controls (.8,1.6) and (3.6,1.4) .. (3.6,0)
 .. controls (3.6,-1.4) and (.8,-1.6) .. (0,-1);
\draw[densely dashed,very thick,gray!80]
 (0,1) .. controls (.8,.4) and (2.2,.65) .. (2.2,0)
 .. controls (2.2,-.65) and (.8,-.4) .. (0,-1);
\begin{scope}[xshift=1.155cm]
\draw[thick,teal!70!black]
 (0,1) .. controls (.8,.4) and (2.2,.65) .. (2.2,0)
 .. controls (2.2,-.65) and (.8,-.4) .. (0,-1);
\fill (0,1) circle(1.3pt);
\fill (0,-1) circle(1.3pt);
\end{scope}
\fill (0,1) circle(1.5pt) node[left]{$f(0)$};
\fill (0,-1) circle(1.5pt) node[left]{$g(0)$};
\draw[->,teal!70!black] (.15,.13)--(.52,.13);
\node[teal!70!black,above] at (.35,.15) {$\tau$};
\node[blue!55!black] at (2.85,1.55) {outer half};
\node[gray!80] at (1.3,-.44) {reflected half};
\node[teal!70!black] at (2.5,-1.03) {translated half};
\end{tikzpicture}
\caption{The disjoint-halves configuration assumed in the proof.
A small right translation puts the reflected half inside the outer half.
The picture is schematic.}
\label{fig:nestedhalves}
\end{figure}
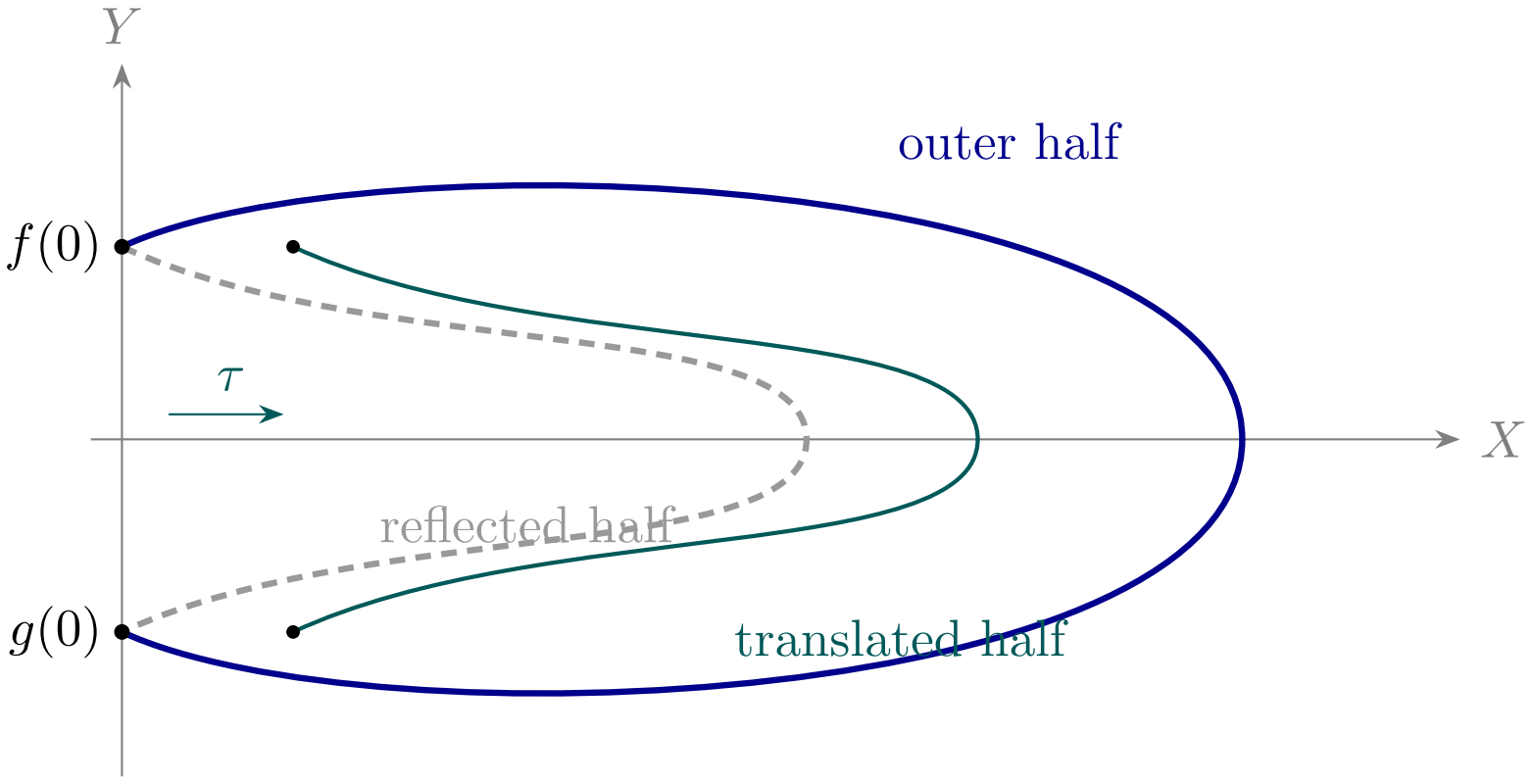

The outer point cannot lie on the axis. If the inner point were
interior to its half-curve, Lemma~\ref{geom:separation} would give
a contradiction. Hence the inner point is one of the two joints.
By reflection in $Y=0$, we may assume that it is the upper joint
$(0,f(0))$.

Thus $\tau_0$ is the first positive abscissa at which the outer arc
reaches height $f(0)$. For $0<X<\tau_0$, we have $g(X)<f(0)<f(X)$.
Suppose that $g(\tau_0)=f(0)$. As $X\uparrow\tau_0$, the height
$g(X)$ approaches $f(0)$ from below. The upper graph of the inner
half, $Y=f(-s)$, decreases from $f(0)$ for small $s>0$, since $p>0$.
For $X<\tau_0$ sufficiently close to $\tau_0$, we can therefore
choose $0<s<X$ with $f(-s)=g(X)$. The points $(s,f(-s))$ and
$(X,g(X))$ then have positive horizontal separation $X-s<\tau_0$,
a contradiction. This also excludes the rightmost point, where $f=g$.

Consequently, $f(\tau_0)=f(0)$ and $f_X(\tau_0)\leq0$.
Since the endpoint heights agree, \eqref{global:energyderivative}
gives $|f_X(\tau_0)|>f_X(0)=p$. Hence $f_X(\tau_0)<-p$.
For sufficiently small $s>0$, this gives
$f(\tau_0+s)<f(-s)<f(\tau_0)$.
By continuity, there is an abscissa $X_s\in(\tau_0,\tau_0+s)$
with $f(X_s)=f(-s)$. Taking also $s<\tau_0$, the inner point
$(s,f(-s))$ and the outer point $(X_s,f(X_s))$ have horizontal
separation $0<X_s-s<\tau_0$, again contradicting minimality.
\end{proof}

\subsubsection{Excluding the first additional turn}
\begin{lemma}\label{geom:noextra}
A smooth simple closed solution of \eqref{ode:main} has no
additional turns.
\end{lemma}
\begin{proof}
Suppose otherwise and use Lemma~\ref{geom:location}.
Let $t\in(0,c)$ be the first additional turn, a maximum of $g$.
Write $(X_-,X_+)=(-a,b)$ with $a,b>0$.
The upper graph is strictly concave on $(-a,t)$.
Indeed, oriented in increasing $X$, it starts with curvature
$A(-a)<0$ at the leftmost point. Before $t$, $u,v>0$, so
\eqref{global:kflux} makes $WK$ decrease and keeps the curvature negative.
Thus
\[
 f_X(0)>0,\qquad g_X(0)<0,\qquad f_X>g_X\quad(0\leq X\leq t).
\]
For small positive $X$ this gives
$f(X)>f(-X)$ and $g(X)<g(-X)$.

All horizontal tangencies have positive abscissa, so the curve cannot
be invariant under $X\mapsto-X$.
Lemma~\ref{geom:mirrorintersection} therefore supplies an intersection
of the two halves. Let $z>0$ be the first loss of the strict
inequalities. Before this contact, the outer interval $[g(X),f(X)]$
strictly contains the inner interval $[g(-X),f(-X)]$.
We have $z<\min(a,b)$. If $b<a$, the outer interval
shrinks to a point at $X=b$, while the inner interval still has
positive length. Thus the first contact must occur before $X=b$.
If $a<b$ and the first contact occurred at $X=a$, let $Y_c$
be its height. Along the two inner branches, a short arc length
$s$ from the endpoint gives $a-X=O(s^2)$ and
$Y=Y_c\pm s+O(s^2)$. The contacting outer graph is regular,
so its height at the same abscissa is $Y_c+O(s^2)$.
Thus one inner branch would already lie outside the outer interval.
Finally, if $a=b$ and $z=a$, both intervals collapse to the
same point. Uniqueness at their common vertical tangent would give
reflection invariance, which we have excluded.

At an upper contact, transversality gives
\[
 f(z)=f(-z),\qquad f_X(z)<-f_X(-z)<0.
\]
At a lower contact it gives
\[
 g(z)=g(-z),\qquad g_X(z)>-g_X(-z)>0.
\]
Equality of the slopes instead would give reflection by ODE uniqueness.
We consider these two possibilities separately.

\emph{Upper contact.}
Since $f$ increases through $t$, this requires $z>t$.
The strict lower inequality at $t$ gives $g(-t)>g(t)>0$.
As $g$ decreases on the negative axis,
$f(-z)>g(-z)>g(-t)>0$.
Consequently $f(X)>f(-X)>0$ for $0<X<z$.
Evenness of $W$ and \eqref{geom:squared} now give
\[
 (\mathcal I_f-\mathcal I_{f(-\cdot)})_X>0.
\]
The difference starts at zero. At $z$ the graph values agree, so
$\mathcal I_f(z)>\mathcal I_{f(-\cdot)}(z)$ means
$|f_X(z)|<|f_X(-z)|$, contrary to the contact slope inequality.

\emph{Lower contact.}
If the common height is nonpositive, then
$g(X)<g(-X)<0$ for $0<X<z$.
The same $\mathcal I$ comparison again gives the impossible ordering
$|g_X(z)|<|g_X(-z)|$.
Thus the common height is positive.

Put $\mathcal P_*=\operatorname{sech}^d a$, the value at the leftmost
vertical point. Whenever $0<r\leq z$ and $g(-r)>0$, both left graphs
are positive from $X=-a$ to $X=-r$.
Traverse each in increasing $X$.
On $f$ we have $v>0$, so $\mathcal P$ decreases; on $g$ we have
$v<0$, so it increases. Formula~\eqref{geom:momentum} yields
\begin{equation}\label{geom:leftbracket}
 \mathcal P_f(-r)<\mathcal P_*<\mathcal P_g(-r).
\end{equation}
At the lower contact the slope inequality and evenness in $X$ give
\begin{equation}\label{geom:contactmomentum}
 \mathcal P_g(z)>\mathcal P_g(-z)>\mathcal P_*.
\end{equation}

If $z\leq t$, strict concavity and $\delta'>0$ give
$f_X(-z)>f_X(z)>g_X(z)>0$.
Hence $\mathcal P_f(-z)>\mathcal P_g(z)$, contradicting
\eqref{geom:leftbracket} and \eqref{geom:contactmomentum}.

It remains to consider $z>t$.
Let $\ell\in(0,t)$ be the last zero of $g$ before this first maximum.
It exists because the preceding minimum is negative and has positive
abscissa. We have $g_X(\ell)>0$ and $g(-\ell)>g(\ell)=0$.
Concavity and $\delta'>0$ again give
$f_X(-\ell)>f_X(\ell)>g_X(\ell)>0$.
Therefore
\[
 \mathcal P_g(\ell)<\mathcal P_f(-\ell)<\mathcal P_*.
\]
Lemma~\ref{geom:zerocrossings} makes $\mathcal P_g$ decrease at each
subsequent zero crossing up to the last one before $z$.
After that last zero, $g>0$ and $g_X>0$ up to $z$:
a maximum there would require a positive minimum to recover
$g_X(z)>0$, which is impossible.
Thus \eqref{geom:momentum} makes $\mathcal P_g$ decrease on this
last segment too. We obtain
\[
 \mathcal P_g(z)<\mathcal P_g(\ell)<\mathcal P_*,
\]
contradicting \eqref{geom:contactmomentum}.\qedhere

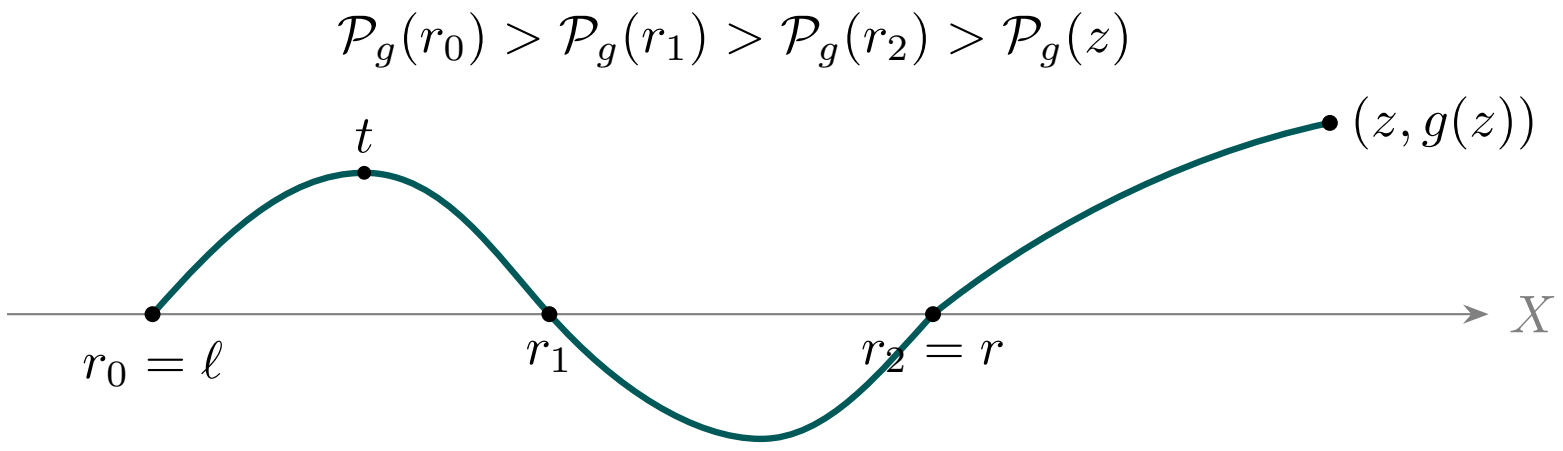
\begin{figure}[htbp]
\centering
\begin{tikzpicture}[x=1.75cm,y=1.1cm,>=Stealth,
  every node/.style={font=\small}]
\draw[->,gray] (0,0)--(5.6,0) node[right]{$X$};
\draw[very thick,teal!70!black]
 (.55,0) .. controls (.8,.45) and (1.05,.85) .. (1.35,.85)
 .. controls (1.65,.85) and (1.85,.35) .. (2.05,0)
 .. controls (2.3,-.45) and (2.6,-.75) .. (2.85,-.75)
 .. controls (3.1,-.75) and (3.3,-.35) .. (3.5,0)
 .. controls (3.85,.45) and (4.4,.95) .. (5,1.15);
\foreach \xx/\lab in {.55/{r_0=\ell},2.05/{r_1},3.5/{r_2=r}}{
 \fill (\xx,0) circle(1.5pt);
 \node[below] at (\xx,-.04) {$\lab$};
}
\fill (1.35,.85) circle(1.3pt) node[above]{$t$};
\fill (5,1.15) circle(1.5pt) node[right]{$(z,g(z))$};
\node at (2.75,1.65)
 {$\mathcal P_g(r_0)>\mathcal P_g(r_1)>
   \mathcal P_g(r_2)>\mathcal P_g(z)$};
\end{tikzpicture}
\caption{The last case in the proof. The value of $\mathcal P_g$
decreases at successive zero crossings and on the final positive,
increasing segment. The curves are shown schematically.}
\label{fig:zerocrossings}
\end{figure}
\end{proof}

\begin{proposition}[Convexity and horizontal tangencies]\label{global:horizontal}
For every integer $m\geq1$, a smooth simple closed solution of
\eqref{ode:main} has strictly positive Euclidean curvature in
counterclockwise orientation. In particular, it is strictly convex
and has exactly two horizontal tangencies.
\end{proposition}
\begin{proof}
Lemma~\ref{geom:noextra} and the endpoint slopes give one maximum of
$f$ and one minimum of $g$. Thus there are exactly two horizontal
tangencies. The four coordinate extrema alternate along the curve.
Their counterclockwise curvatures are
\[
 A(X_+),\quad B(Y_{\max}),\quad -A(X_-),\quad -B(Y_{\min}),
\]
all strictly positive. On each intervening arc $u,v$ have fixed nonzero
signs, so \eqref{global:kflux} makes $WK$ monotone.
Its two endpoint values are positive, hence it is positive throughout
that arc. Thus $K>0$ on the entire simple closed curve, proving strict
convexity.
\end{proof}

\subsection{The last crossing of two graphs}\label{subs:ts2}
We give one observation that will be used for both reflections.
In either graph representation below, the desired symmetry is $f=h$.

\begin{lemma}\label{geom:lastcross}
Write a smooth simple closed solution of \eqref{ode:main} as
$X=f(s)>-h(s)$ with $s=Y$, or as $Y=f(s)>-h(s)$ with $s=X$.
Let $(a,b)$ be the interval of the independent coordinate, with
$a<0<b$, and put $p=f'$, $q=h'$, where primes are $s$-derivatives.
If $f\ne h$, after reflecting the profile across one or both
coordinate axes, if necessary, and relabeling the graphs,
we may assume that the last crossing $t$ of $f$ and $h$ satisfies
\[
 0\leq t<b,\qquad f(t)=h(t)>0,\qquad f>h\quad\hbox{on }(t,b).
\]
Then
\[
 p>q\quad\hbox{on }[t,b),\qquad p(t)>|q(t)|.
\]
\end{lemma}
\begin{proof}
In both cases $a<0<b$, the width $f+h$ is positive inside, and
$f=-h$ at the endpoints. Both slopes tend to $+\infty$ at $a$ and
to $-\infty$ at $b$. If $f=h$ at an endpoint, that point is on the
axis of reflection and the curve meets it perpendicularly. Uniqueness
in \eqref{ode:main} gives symmetry. We may therefore assume that
$f-h$ is nonzero at the endpoints.

Let $w=f-h$ and $\psi=\arctan p-\arctan q$. Subtracting the graph
equations gives
\[
 \psi'=D(s)(p-q)-\{C(f)-C(h)\},
\]
where $(D,C)=(B,A)$ for inverse graphs and $(D,C)=(A,B)$ for
direct graphs. In particular, $D$ has the sign of $s$, $C$ is
strictly increasing, and $\psi$ tends to zero at both ends.

Suppose $w>0$ from a point $s_0\geq0$ up to $b$. Then $\psi(s_0)>0$.
Indeed, if $\psi(s_0)\leq0$, then $p(s_0)\leq q(s_0)$ and
$\psi'(s_0)<0$. The same argument keeps $\psi$ strictly decreasing
as long as $w>0$, contrary to its limit at $b$.
In particular $w$ cannot be positive everywhere, since applying
this argument at zero in the two directions gives opposite signs
for $\psi(0)$. Interchanging $f,h$ rules out $w<0$ everywhere.

There is therefore a crossing. Reverse $s$ if necessary to have a
crossing in $[0,b)$, take the last one $t$, and interchange $f,h$
if necessary to make $w>0$ after $t$. We just proved $p>q$ on
$(t,b)$, and equality at $t$ is excluded by graph uniqueness.
Also $f(t)=h(t)=(f(t)+h(t))/2>0$.

To compare the absolute slopes, use $\mathcal J$ for inverse graphs
and $\mathcal I$ for direct graphs in \eqref{geom:squared}.
Denote either quantity by $H_z$ and write $W_z$ for the weight on
the graph of $z$. On $(t,b)$ we have $f^2-h^2=w(f+h)>0$, so
$W_f<W_h$. Since $H_f$ and $H_h$ both tend to zero at $b$,
\[
 H_h(t)-H_f(t)=2\int_t^b D(s)\{W_h^2-W_f^2\}\,ds>0.
\]
At $t$ the weights agree. Thus $p(t)^2>q(t)^2$, which together
with $p(t)>q(t)$ gives $p(t)>|q(t)|$.
\end{proof}

\subsection{Reflection in \texorpdfstring{$X=0$}{X=0}}\label{subs:X=0}
\begin{proposition}\label{global:horizontalcriterion}
A smooth simple closed solution of \eqref{ode:main} with exactly
two horizontal tangencies is invariant under $X\mapsto-X$.
\end{proposition}
\begin{proof}
Write $X=f(y)>-h(y)$ on $(a,b)$. Suppose $f\ne h$ and choose
$t,p,q$ as in Lemma~\ref{geom:lastcross}. We will obtain a
contradiction by evaluating the same quantity at $t$ in two ways.
We adapt the  comparison argument of Perdomo--Wei~\cite[Lemma~2.6]{PW}.

For an inverse graph $X=z(y)$ put $r=z'$, $\Gamma=\sqrt{\cos(2y)}$,
and
\[
 U_z=\frac{\cos^m(2y)\operatorname{sech}^{2m}z}{\sqrt{1+r^2}},
 \qquad P_z=rU_z,\qquad T_z=2m\tanh z\,U_z-BP_z.
\]
The two identities we need are
\begin{equation}\label{moment:pair}
 P_z'=-(d+2mr^2)\tanh z\,U_z,\qquad
 (\Gamma T_z)'=-2m\Gamma\sec^2(2y)P_z.
\end{equation}
Indeed, $r'=(1+r^2)(Br-d\tanh z)$ gives
\[
 \frac{U_z'}{U_z}=-B-2mr\tanh z-\frac{rr'}{1+r^2}
                =r\tanh z-B(1+r^2).
\]
Differentiating $rU_z$ now gives the first identity. For the second,
differentiate $T_z$ and use the first identity to obtain
\[
 T_z'=(2m-B')P_z+B\tanh z\,U_z
     =\frac{B}{2m}T_z-2m\sec^2(2y)P_z.
\]
Here $B'=4m+B^2/m$ and $\Gamma'/\Gamma=-B/(2m)$.

Put $M=P_f-P_h$ and $Z=T_f-T_h$. At $b$, $f=-h$ and both
slopes tend to $-\infty$. Hence $M,Z$ tend to zero. Integrating
the second identity gives
\begin{equation}\label{moment:forcing}
 \Gamma(y)Z(y)=2m\int_y^b\Gamma(s)\sec^2(2s)M(s)\,ds.
\end{equation}

We claim that $M>0$ on $[t,b)$. Since $p>q$ and $|f|\geq|h|$,
\[
 \operatorname{sech}^{2m}f\,\frac{p}{\sqrt{1+p^2}}
 >
 \operatorname{sech}^{2m}h\,\frac{q}{\sqrt{1+q^2}}
 \qquad\hbox{whenever }q\leq0.
\]
Thus $M>0$ near $b$, and it is also positive at $t$ where $f=h$.
At a last zero $y_0$ of $M$ we would have $M'(y_0)\geq0$,
$p>q>0$, and $Z(y_0)>0$ by \eqref{moment:forcing}. Since $M=0$ there,
\[
 \tanh f\,U_f>\tanh h\,U_h.
\]
The left side is positive because $f>h$ and $f+h>0$. Multiplying
the left side by $d+2mp^2$ and the right side by the smaller positive
number $d+2mq^2$ preserves the strict inequality. The first identity
in \eqref{moment:pair} now gives $M'(y_0)<0$, a contradiction.

It follows from \eqref{moment:forcing} that $Z(t)>0$.
But $f(t)=h(t)>0$ and $p(t)>|q(t)|$ give $U_f(t)<U_h(t)$.
Since $B(t)\geq0$, we get
\[
 Z(t)=2m\tanh f(t)\{U_f(t)-U_h(t)\}-B(t)M(t)<0.
\]
This contradiction proves the reflection.
\end{proof}

\subsection{Reflection in \texorpdfstring{$Y=0$}{Y=0}}\label{subs:Y=0}
\begin{proposition}\label{global:secondreflection}
A smooth simple closed solution of \eqref{ode:main} invariant
under $X\mapsto-X$ is also invariant under $Y\mapsto-Y$.
\end{proposition}
\begin{proof}
By Proposition~\ref{global:vertical} write $Y=f(X)>-h(X)$ on
$(-a,a)$. Both graphs are even. Thus the width $\delta=f+h$
has its unique maximum at zero by Lemma~\ref{global:widthmaximum},
and $\delta'\leq0$ on $[0,a)$. If $f\ne h$, the last crossing
from Lemma~\ref{geom:lastcross} gives
\[
 \delta'(t)=p(t)+q(t)>0,\qquad t\geq0,
\]
a contradiction.
\end{proof}

\begin{theorem}[Global reflection of embedded profiles]\label{global:reflection}
For every integer $m\geq1$, every smooth simple closed solution of \eqref{ode:main}
is invariant under both coordinate
reflections. It consists of four reflected monotone quarters and is strictly
convex in the Euclidean $(X,Y)$ coordinates.
\end{theorem}
\begin{proof}
Propositions~\ref{global:vertical} and~\ref{global:horizontal} give
the two tangency counts and strict convexity. Propositions
\ref{global:horizontalcriterion} and~\ref{global:secondreflection}
then give the two reflections.
The unique positive and negative extrema of $X$ are fixed individually
by $Y\mapsto-Y$, so they are $(\pm a,0)$. The unique maximum and
minimum of $Y$ are fixed individually by $X\mapsto-X$, so they are
$(0,\pm b)$, with $a,b>0$.

The two graphs are $f$ and $-f$, where $f>0$ in $(-a,a)$ and $f$
is even. Its unique horizontal point is its maximum at zero.
Thus $f'<0$ on $(0,a)$ and $f'>0$ on $(-a,0)$.
The remaining three arcs are its reflections, so all four quarters
have strictly monotone coordinates.
\end{proof}


\section{Uniqueness of examples with double symmetry}\label{Uniqueness}

In this section we show, for every integer $n\geq2$, that there is
only one simple closed profile invariant under reflection across both
axes $X=0$ and $Y=0$. Since the examples of Carlotto and Schulz have
these symmetries, this identifies the unique example with both
reflections. The two reflections are hypotheses throughout this section.

Let $m=n-1$ and $d=2m+1$. As we saw at the end of
Theorem~\ref{global:reflection}, the two reflections give four
copies of the upper right arc.

\begin{definition}\label{def:closingquarter}
A \emph{closing quarter} is a solution arc of \eqref{ode:main}
oriented from $(a,0)$ with $\beta=0$ to $(0,b)$ with
$\beta=\pi/2$, where $a>0$ and $0<b<\pi/4$, such that
\[
 X_\sigma<0,\qquad Y_\sigma>0,\qquad
 0<\beta<\pi/2,\qquad K=A(X)\cos\beta+B(Y)\sin\beta>0
\]
in its interior. The endpoint angles mean that the arc meets
both coordinate axes perpendicularly.
\end{definition}

Carlotto--Schulz construct such an arc for every integer $n\geq2$
in the proof of \cite[Theorem~1.1, p.~11]{CS}. It remains to prove
that there is at most one.



\subsection{Shooting from the horizontal tangent}
We will vary the height of the horizontal tangent. This choice keeps
$Y$ below the singular value $\pi/4$ and allows us to use the angle
comparison directly at $Y=0$.

For $0<e<\pi/4$ start at $(0,e)$ with $\beta=\pi/2$ and follow
\eqref{ode:main} backwards. If $s$ is arc length in this direction,
the equations are
\begin{equation}\label{shoot:backward}
 X_s=\sin\beta,\qquad Y_s=-\cos\beta,\qquad \beta_s=-K.
\end{equation}
Here $\beta$ still denotes the angle for the original orientation.
Stop the first time either $Y=0$ or $\beta=0$. The quarter closes
exactly when these two events occur together.

\begin{lemma}\label{shoot:firstexit}
For $e\in(0,\pi/4)$, let $(X,Y,\beta)$ solve
\eqref{shoot:backward} with initial data
$(X,Y,\beta)(0)=(0,e,\pi/2)$. It reaches $Y=0$ or $\beta=0$
in finite arc length $s$. At this first exit,
$X>0$, $Y_s<0$ and $\beta_s<0$.
\end{lemma}
\begin{proof}
Initially $K=B(e)>0$. Until the first exit, $X$ increases, $Y$
decreases and $0<\beta<\pi/2$, so $K$ remains positive.
Fix a small $s_1>0$ before exit. For $s\geq s_1$ before exit,
\[
 K\geq A(X(s_1))\cos\beta(s_1)>0.
\]
Thus the angle must reach zero in finite time unless $Y$ reaches
zero first. The solution can be continued until then, since
$0\leq Y\leq e<\pi/4$ and $0\leq X\leq s$. The same lower bound
for $K$ and the inequality $\beta\leq\beta(s_1)<\pi/2$ give the
two strict signs at exit.
\end{proof}

\begin{definition}\label{def:closingheight}
An initial height $b\in(0,\pi/4)$ is a \emph{closing height} if the
solution of \eqref{shoot:backward} starting at $(0,b)$ with
$\beta=\pi/2$ reaches $Y=0$ and $\beta=0$ simultaneously at its
first exit. For nearby initial heights $e$, continue the trajectories
a little if necessary to reach $Y=0$, and define
$F(e)=-\beta\big|_{Y=0}$.
\end{definition}

The function $F$ is smooth near $b$ by $Y_s<0$ and smooth dependence
on the initial data, and $F(b)=0$. Our goal is to prove $F'(b)>0$
at every closing height.

\subsection{A slope estimate for a positive quarter}
For a closing quarter written as $Y=y(x)$, with $x=X$, the slope
$P=y'$ satisfies $P<0$ and
$P'=(1+P^2)\{A(x)P-B(y)\}<0$ in the interior, since $A,B>0$.
Primes in this subsection denote differentiation with respect to $x$.
The following estimate is analogous to Duan's slope estimate
\cite[Lemma~9, equation~(11)]{Duan}. We use the quantity
$xP'-P$ as in Perdomo--Wei~\cite[Lemma~5.2]{PW}.

\begin{lemma}\label{shape:lemma}
Let a closing quarter for an integer $m\geq1$ have endpoints
$(0,b)$ and $(a,0)$, where $a>0$ and $0<b<\pi/4$.
Write it as $Y=y(x)$ on $(0,a)$, and put
$P=y'$ and $B_0=B(b)=2m\tan(2b)$, where primes denote
differentiation with respect to $x$.

Then $xP'/P>1$ on $(0,a)$, and
\begin{equation}\label{shape:bounds}
 P<-B_0x,\qquad a^2<\frac{2b}{B_0}<\frac1{2m}.
\end{equation}
For the inverse graph $x=g(y)$ on $(0,b)$, put $p=g_y$.
Then
\begin{equation}\label{shape:inverse}
 (gp)_y<0,\qquad
 g\,(\arctan p)_y<-\frac{p^2}{1+p^2}.
\end{equation}
\end{lemma}
\begin{proof}
Let $Q=xP'-P$ and $q=(1+P^2)^{-1}$. Since $Q'=xP''$ and
$qP'=AP-B$, differentiation gives
\[
 qQ'=x\{2P(qP')^2+(A_x-B_y)P+AP'\}.
\]
Subtracting $AQ$ cancels the term $xAP'$. Using $B_y=4m+B^2/m$
we obtain
\begin{equation}\label{shape:Q}
 qQ'-AQ=xP\left\{2(AP-B)^2-\frac{B^2}{m}
                   +A_x+\frac{A}{x}-4m\right\}.
\end{equation}
The first two terms inside the braces have positive sum, since
$AP<0<B$ and $m\geq1$.

First consider the interval where $xA(x)\leq1$. Since $A_x$ is
decreasing on $x>0$, its average $A(x)/x$ is greater than $A_x(x)$.
Also $\tanh x<x$, so
\[
 A_x=d-d\tanh^2x>d-xA(x)\geq d-1=2m.
\]
Thus the braces in \eqref{shape:Q} are positive. As $P<0$, we have
$Q'-(A/q)Q<0$. Multiplication by $\exp(-\int_0^x A(r)/q(r)\,dr)$ and $Q(0)=0$
give $Q<0$ on this interval for $x>0$.

Since $xA(x)$ increases, it only remains to consider $xA(x)>1$.
Here the graph equation itself gives
\[
 qQ=(xA-q)P-xB<0.
\]
This proves $Q<0$ throughout the open quarter, or equivalently
$xP'/P>1$.
Now $(P/x)'<0$ and $P'(0)=-B_0$ imply $P<-B_0x$.
Integration to the continuous endpoint $y(a)=0$ yields
$a^2<2b/B_0<1/(2m)$, using $B_0=2m\tan(2b)>4mb$.
The strict integral inequality is preserved in the endpoint limit
by its strictness on any fixed interior subinterval.
The inverse identities follow from
\[
 (gp)_y=\frac{1-xP'/P}{P^2}
       =p^2+g(1+p^2)(\arctan p)_y<0.
\]
\end{proof}

\subsection{An explicit angle comparison}
For the inverse graph write
\[
 x=g(y),\quad p=g_y<0,\quad\Lambda=1+p^2,\quad
 \theta=\arctan p,\qquad\theta_y=B(y)p-A(g).
\]
Vary the initial height in $y(0;e)=e$, $y_x(0;e)=0$.
At fixed $y$, put $\eta=\partial_e g$, $\zeta=\partial_e\theta$,
evaluated at $e=b$. Since $p=X_s/Y_s=-\tan\beta$,
we have $\theta=-\beta$. In particular
\[
 F'(b)=\zeta(0).
\]
We will prove that this number is positive by comparing $\zeta$
with a positive supersolution.
The variation equations are
\[
 \eta_y=\Lambda\zeta,\qquad
 \zeta_y=B\Lambda\zeta-A_x\eta.
\]
Since $A_x>0$, the second equation expresses $\eta$ in terms of
$\zeta$ and $\zeta_y$. Differentiating it and using the first equation
gives $L\zeta=0$, where
\begin{equation}\label{angle:operator}
 Lz=A_x\left(\frac{z_y-B\Lambda z}{A_x}\right)_y+A_x\Lambda z.
\end{equation}
Here and below $A_x$ is evaluated at $x=g(y)$. In fact,
$(\zeta_y-B\Lambda\zeta)/A_x=-\eta$, so its derivative is
$-\Lambda\zeta$.

We adapt the comparison in \cite[Lemma~11]{Duan} to  the coefficients \(A\) and \(B\).
Put $x=g(y)$, $t=\tanh x$, $\tau=p^2/\Lambda$, and choose
\[
 f(x)=1+xA(x)=1+d x\tanh x.
\]
For $A(x)=x/2$ this factor would be $1+x^2/2$, as in Duan's comparison.
We use $h=-B_0p f(g)$, which is positive because $p<0$.
The choice of $f$ will give a cancellation at the initial endpoint.
It also makes the following calculation simple. Indeed, $p_y=\Lambda
\theta_y$ gives
\[
 (pf)_y-B\Lambda pf=p^2 f_x-A\Lambda f.
\]
Substitute in \eqref{angle:operator}, using
$A_{xx}/A_x=-2t$ and $\Lambda_y=2p\Lambda\theta_y$, to obtain
\begin{equation}\label{angle:product}
 \mathcal S:=\frac{L(pf)}{\Lambda p}
 =2(f_x-Af)\theta_y-A(f_x+2tf)+\tau(f_{xx}+2tf_x).
\end{equation}
We now show that $\mathcal S<0$.

\medskip
\noindent\emph{Bounds on the angle.}
Put $R=-x\theta_y$. We claim that
\begin{equation}\label{angle:bounds}
 \tau<R<1+xt.
\end{equation}
The first inequality follows from \eqref{shape:inverse}.
For the second, integrating $P<-B_0x$ from \eqref{shape:bounds}
gives $b-y>B_0x^2/2$. Since $B_y\geq4m$,
\[
 B_0-B(y)\geq4m(b-y)>(d-1)B_0x^2.
\]
Using $-P>B_0x$ and $p=1/P$ gives
\[
 R=xA+\frac{xB(y)}{-P}<dxt+1-(d-1)x^2<1+xt,
\]
where the last inequality follows from $t<x$.

\medskip
\noindent\emph{The sign of $\mathcal S$.}
Differentiation of $f=1+dxt$ gives
\[
 f_x-Af=dx\{1-(d+1)t^2\},\qquad f_{xx}+2tf_x=2d,
 \qquad f_x+2tf=(d+2)t+dx(1+t^2).
\]
Consequently \eqref{angle:product} becomes
\begin{equation}\label{angle:sign}
 -\frac{\mathcal S}{d}
 =2(R-\tau)+2(d+1)t^2(1-R)+dt\{x-t+xt^2\}.
\end{equation}
If $R\leq1$, the first and last terms are positive and the middle
one is nonnegative.

If $R>1$, combine the first two terms as
\[
 2(1-\tau)-2\{(d+1)t^2-1\}(R-1).
\]
By \eqref{shape:bounds}, $(d-1)t^2<(d-1)x^2<1$. Thus
$(d+1)t^2-1<2t^2$ and $0<R-1<xt$, so this expression is
greater than $-4xt^3$. The last term in \eqref{angle:sign}
already suffices to compensate for this. Indeed, concavity of
$\tanh$ on $[0,x]$ gives $\tanh r\geq rt/x$, and hence
\[
 x-t=\int_0^x\tanh^2r\,dr\geq\frac{xt^2}{3},\qquad
 dt\{x-t+xt^2\}\geq\frac{4d}{3}xt^3\geq4xt^3.
\]
This proves the strict inequality also when $d=3$.

We have proved, throughout the open quarter,
\begin{equation}\label{angle:trial}
 h:=-B_0p f(g)>0,\qquad Lh=-B_0\Lambda p\,\mathcal S<0.
\end{equation}



\subsection{Sturm comparison and the closing derivative}
We state and prove the version of Sturm comparison used here.
For the general comparison principle see \cite[Section~1.2]{GM}.

\begin{theorem}[Sturm comparison with a positive supersolution]\label{sturm:comparison}
Let $0<T<\infty$, let $\mu\in C^1((0,T))$ be positive, and let
$V\in C((0,T))$. Write
\[
 \mathcal Lz=\frac{(\mu z')'}{\mu}+Vz.
\]
Suppose $z,\phi\in C^2((0,T))$ satisfy
\[
 \begin{gathered}
 \mathcal Lz=0,\qquad \phi>0,\qquad \mathcal L\phi<0,\\
 \lim_{t\downarrow0}\frac z\phi=1,\qquad
 \lim_{t\downarrow0}\mu(\phi z'-z\phi')=0.
 \end{gathered}
\]
Then $z/\phi>1$ and $\mu(\phi z'-z\phi')>0$ on $(0,T)$.
If $\mu$ has a finite positive limit at $T$, $z,\phi$ extend
$C^1$ to $T$, and $\phi(T)=0$, $\phi'(T)<0$, then $z(T)>0$.
\end{theorem}
\begin{proof}
Write $J=\mu(\phi z'-z\phi')$. The initial ratio gives $z>0$
near zero. As long as $z>0$,
\[
 J'=\mu(\phi\mathcal Lz-z\mathcal L\phi)>0.
\]
Since $J$ starts at zero, $(z/\phi)'=J/(\mu\phi^2)>0$.
The ratio is therefore greater than one, which precludes a first
zero of $z$ in $(0,T)$. Under the terminal hypotheses, $J$ has
a finite limit and is strictly increasing, so
\[
 0<J(T)=-\mu(T)z(T)\phi'(T).
\]
This proves $z(T)>0$.
\end{proof}

\begin{proposition}\label{shoot:positiveclosing}
Let $b\in(0,\pi/4)$ be a closing height, and let
$F(e)=-\beta\big|_{Y=0}$ be the local function from
Definition~\ref{def:closingheight}. Then $F'(b)>0$.
\end{proposition}
\begin{proof}
To put \eqref{angle:operator} in the form of
Theorem~\ref{sturm:comparison}, take
\[
 \mu(y)=\frac{\cos^m(2y)\operatorname{sech}^{d-2}g}{\sqrt\Lambda}.
\]
Indeed, $\Lambda_y/(2\Lambda)=p\theta_y$ and $\theta_y=Bp-A$ give
\[
 \frac{\mu_y}{\mu}=-B-(d-2)p\tanh g-p\theta_y
                 =-B\Lambda+2p\tanh g.
\]
This is the coefficient of $z_y$ when \eqref{angle:operator} is
expanded. Thus $Lz=\mu^{-1}(\mu z_y)_y+Vz$ for a continuous
function $V$ on $(0,b)$.

\medskip
\noindent\emph{The horizontal endpoint $(0,b)$.}
Here the slope of the inverse graph is infinite. We check the
initial ratio and flux using the direct graph, which is regular.
In the direct graph let $\xi=\partial_e y(x;e)|_{e=b}$, at fixed $x$,
and put $P=y_x(x;b)$. The inverse variations $\eta,\zeta$ are evaluated
at $e=b$ with $y$ fixed. Differentiating $y(g(y;e);e)=y$ gives $P\eta+\xi=0$.
Using $\eta_y=(1+p^2)\zeta$ and $p=1/P$, we obtain
\begin{equation}\label{angle:initialratio}
 \frac{\zeta}{h}=\frac{D(x)}{-B_0 f(x)},\qquad
 D(x)=\frac{P_x\xi-P\xi_x}{1+P^2}.
\end{equation}
To see the cancellation at zero, put $\chi=\xi_x/(1+P^2)$.
This is the variation of $\arctan P$, so differentiating
$(\arctan P)_x=AP-B$ with respect to the initial height gives
$\chi_x=A\xi_x-B_y\xi$. It follows that
\[
 \begin{aligned}
 D&=(AP-B)\xi-P\chi,\\
 D_x&=A_xP\xi+A(P_x\xi-P\xi_x)=A_xP\xi+A(1+P^2)D.
 \end{aligned}
\]
At zero, $P=0$, $P_x=-B_0$, $\xi=1$, $A=0$ and $A_x=d$.
Consequently
\[
 D(0)=-B_0,\qquad D_x(0)=0,\qquad D_{xx}(0)=-2dB_0.
\]
These are exactly the value and first two derivatives of $-B_0f$
at zero. Also, the graphs $y(x;e)$ are even in $x$ by uniqueness
and oddness of $A$. Thus $D$ and $f$ are smooth and even.
Their quotient in \eqref{angle:initialratio} has value one and
its first three derivatives vanish at zero. Since
$P=-B_0x+O(x^3)$, we get
\[
 \frac{\zeta}{h}\longrightarrow1,\qquad
 \left(\frac{\zeta}{h}\right)_y
 =\frac1P\left(\frac{\zeta}{h}\right)_x=O(x^2).
\]
Finally $\mu=O(x)$ and $h=O(1/x)$, so the weighted flux satisfies
\[
 \mathcal W=\mu(h\zeta_y-\zeta h_y)
 =\mu h^2(\zeta/h)_y=O(x)\longrightarrow0.
\]

\medskip
\noindent\emph{The vertical endpoint $(a,0)$.}
Here $Y_s=-1$ in \eqref{shoot:backward}. Extend the regular system
slightly past this point.
Smooth dependence and the implicit function theorem give inverse graphs
$X=g(y;e)$ on a common interval about $y=0$ for $e$ close to $b$.
Thus $\zeta(0)$ is a derivative at fixed height even when the nearby
vertical tangency moves. In particular $\zeta,h$ are smooth there and
\[
 \begin{gathered}
 p(0)=0,\qquad p_y(0)=-A(a),\qquad h(0)=0,\\
 h_y(0)=B_0A(a)f(a)>0,\quad
 \mu(0)=\operatorname{sech}^{d-2}a>0.
 \end{gathered}
\]
Apply Theorem~\ref{sturm:comparison} with $t=b-y$, weight $\mu(b-t)$,
potential $V(b-t)$, solution $\zeta(b-t)$ and supersolution $h(b-t)$.
The initial ratio is $1$ and the initial weighted flux is
$-\mathcal W\to0$. At $t=b$, the supersolution vanishes with
negative derivative. The terminal conclusion gives
\begin{equation}\label{angle:terminal}
 \zeta(0)>0.
\end{equation}
Since $F'(b)=\zeta(0)$, the proof is complete. The terminal part
of the comparison is important here. Positivity on the open interval
alone would give only a nonnegative limit.
\end{proof}

\subsection{Existence and uniqueness of the closing quarter}
\begin{theorem}\label{shoot:unique}
For every integer $m\geq1$ there is exactly one closing quarter.
\end{theorem}
\begin{proof}
Existence follows from the construction of Carlotto and Schulz
\cite[proof of Theorem~1.1, p.~11]{CS}. For uniqueness, let
$Y_e,\beta_e$ denote the values at the first exit in
Lemma~\ref{shoot:firstexit} and set
\[
 \mathcal G(e)=Y_e-\beta_e,\qquad 0<e<\pi/4.
\]
This function is negative when $Y$ reaches zero first, positive when
$\beta$ reaches zero first, and zero exactly at a closing.

The function $\mathcal G$ is continuous. Indeed, at a single exit
the vanishing quantity has strictly negative derivative, so its
zero varies smoothly with the initial height. At a simultaneous
exit both zero times vary smoothly and the first exit time is
their minimum. In either case, on the preceding compact part of
the trajectory both quantities stay positive for nearby heights
by continuous dependence.

Near a closing height $b$, the local function $F(e)=-\beta|_{Y=0}$
has the same sign as $\mathcal G(e)$. This is immediate if $Y$
vanishes first. If $\beta$ vanishes first, it continues decreasing
until the nearby zero of $Y$, since $\beta_s<0$ at the closing.
By Proposition~\ref{shoot:positiveclosing}, $F'(b)>0$. Thus every
zero of $\mathcal G$ has negative values immediately to its left
and positive values immediately to its right.

Two such zeros are impossible. If $b_1<b_2$ were two, take the
first zero after $b_1$ in $(b_1,b_2]$. It exists by continuity
and the strict sign just to the right of $b_1$. The function would
be positive up to this next zero, contradicting the sign on its left.
\end{proof}

\begin{corollary}\label{shoot:symmetricunique}
For every integer $n\geq2$, there is exactly one simple closed
solution image of \eqref{ode:main} invariant under both
$X\mapsto-X$ and $Y\mapsto-Y$. It is the profile of the
Carlotto--Schulz example.
\end{corollary}
\begin{proof}
Theorem~\ref{global:reflection} reduces such an image to a closing
quarter, which is unique by Theorem~\ref{shoot:unique}. The example
in \cite[Theorem~1.1]{CS} has precisely these reflected quarters.
\end{proof}

\begin{proof}[Proof of Theorem~\ref{ode:classification}]
An embedded minimal hypersurface of the form \eqref{grh:profile}
gives a simple closed solution of \eqref{ode:main}.
By Theorem~\ref{global:reflection} its image has both symmetries.
Corollary~\ref{shoot:symmetricunique} identifies that image with
the profile of Carlotto and Schulz. Inverting \eqref{ode:change}
recovers the same spherical profile, and \eqref{grh:profile} then
gives the same hypersurface up to ambient isometry.
\end{proof}


\end{document}